\documentclass[english]{article}
\usepackage[T1]{fontenc}
\usepackage[utf8]{inputenc}
\usepackage{enumitem}
\usepackage{amsmath}
\usepackage{amsthm}
\usepackage{amssymb}
\usepackage[a4paper]{geometry}
\usepackage[all]{xy}

\makeatletter

\newlist{ilist}{enumerate}{3}
\setlist[ilist,1]{label=(\roman*)}
\setlist[ilist,2]{label=\arabic*.}
\setlist[ilist,3]{label=(\alph*)}	

\newlist{alist}{enumerate}{3}
\setlist[alist,1]{label=(\alph*)}
\setlist[alist,2]{label=\arabic*.}
\setlist[alist,3]{label=(\roman*)}	

\newlist{Ilist}{enumerate}{3}
\setlist[Ilist,1]{label=\Roman*.}
\setlist[Ilist,2]{label=(\alph*)}
\setlist[Ilist,3]{label=(\roman*)}		

\setlist[ilist]{topsep=0.2em, itemsep=-0.2em}
\setlist[alist]{topsep=0.2em, itemsep=-0.2em}
\setlist[Ilist]{topsep=0.2em, itemsep=-0.2em}

\makeatother

\providecommand\theoremname{Theorem}
\theoremstyle{plain}
\newtheorem{thm}{\protect\theoremname}
\providecommand\definitionname{Definition}
\theoremstyle{definition}
\newtheorem{defn}[thm]{\protect\definitionname}
\providecommand\lemmaname{Lemma}
\theoremstyle{plain}
\newtheorem{lem}[thm]{\protect\lemmaname}
\usepackage{babel}
\begin{document}

\global\long\def\RR{\mathbb{R}}%
\global\long\def\SSS{\mathbb{S}}
\global\long\def\al{\alpha}%
\global\long\def\ep{\varepsilon}%
\global\long\def\la{\lambda}%
\global\long\def\mcb{\mathcal{B}}%
\global\long\def\mcf{\mathcal{F}}%
\global\long\def\rpn{\mathbb{RP}^{n}}%
\global\long\def\NN{\mathbb{N}}%
\global\long\def\del{\partial}%

\title{A condition for real, simple and dominant eigenvalues}
\author{Kemal Ilgar Eroğlu}
\maketitle
\begin{abstract}
Inspired by a result related to the dynamics of iterated function
systems on the real projective space $\rpn$, we obtain a Krein-Rutman
type theorem which gives necessary and sufficient conditions for the
existence of a real, simple and dominant eigenvalue for a matrix $A\in GL(n+1,\RR)$.
Specifically, we prove that if there is a closed set $C\subseteq\rpn$
with nonempty interior such that the projective map $f_{A}$ induced
by $A$ maps $C$ into itself contractively with respect to a metric
which is bi-Lipschitz equivalent to the round metric on $\rpn$, then
the unique fixed point of $f_{A}$ in $C$ corresponds to an eigenvector
of $A$ whose eigenvalue is real, simple and dominant.
\end{abstract}

\section{Introduction\label{sec:Introduction}}

The main motivation for this work is a question raised by a gap in
one of the proofs in the remarkable work \cite{Barnsley2012} by
Barnsley and Vince where they lay out the foundations of the study
of projective iterated function systems (IFS) in real projective spaces.
One of the key results they prove is the one below. Related definitions
and notation will be introduced in Section~\ref{sec:Preliminaries}:
\begin{thm}[{\cite[Theorem 1]{Barnsley2012}}]
\label{thm:BVThm1}If $\mcf$ is a projective IFS on $\rpn$, then
the following statements are equivalent:
\begin{enumerate}
\item [(1)]$\mcf$ has an attractor that avoids a hyperplane.
\item [(2)]There is a nonempty open set $U$ that avoids a hyperplane such
that $\Phi_{\mcf}(\overline{U})\subseteq U$ .
\item [(3)]There is a nonempty finite collection of disjoint convex bodies
$\{C_{i}\}$ such that $\Phi_{\mcf}\left(\bigcup_{i}C_{i}\right)\subseteq\mathrm{int}\,\left(\bigcup C_{i}\right)$.
\item [(4)]There is a nonempty open set $U\subseteq\rpn$ such that $\Phi_{\mcf}$
is contractive on $\overline{U}$.
\end{enumerate}
\end{thm}

It turns out that there is a gap in the proof of \cite[Lemma 8]{Barnsley2012}
which is part of the implication (4)$\implies$(1). The error seems
to arise from an implicit assumption that $\Phi_{\mcf}$ maps $\overline{U}$
into $U$ (this happens if and only if $f(\overline{U})\subseteq U$
for each $f\in\mcf$). This is not a fundamental error in the sense
that the open set $U$ constructed when proving (3)$\implies$(4)
does satisfy $\Phi_{\mcf}(\overline{U})\subseteq U$. Therefore, amending
statement (4) as
\begin{enumerate}
\item [(4$'$)] There is a nonempty open set $U\subseteq\rpn$ such that
$\Phi_{\mcf}$ is contractive on $\overline{U}$ and $\Phi_{\mcf}(\overline{U})\subseteq U$.
\end{enumerate}
resolves the issues. Besides, whenever condition (4) is used elsewhere,
it is always such that the extra condition $\Phi_{\mcf}(\overline{U})\subseteq U$
is valid, therefore the rest of the results are not affected. Indeed
the condition $\Phi_{\mcf}(\overline{U})\subseteq U$ arises quite
naturally, and the understanding in the related literature is that
this condition shall be sought whenever contractive behavior is to
be expected.

It is to be noted that the contractivity in statement (4) or (4$'$)
is with respect to any metric on $\overline{U}$ which induces the
topology inherited from $\rpn$. Indeed the proof of (3)$\implies$(4)
involves an ingenious construction of such a suitable metric which
is defined on $\overline{U}$ only.

The condition $\Phi_{\mcf}(\overline{U})\subseteq U$ is also familiar to the readers due to its similarity
to a fundamental result in linear dynamics, namely, the Krein-Rutman
Theorem \cite{KreinRutman1948}. It is a generalization of the earlier,
well-known Perron-Frobenius Theorem \cite{Frobenius1912} which states
that if a map $A\in GL(n+1,\RR)$ maps the first orthant $\RR^{n+1}_{\geq0}$
into its interior, then in this interior there is a unique eigendirection
corresponding to a real, simple and dominant eigenvalue of $A$. The
Krein-Rutman Theorem states that if $C\subseteq\RR^{n+1}$ is a proper,
closed, convex cone and $A$ maps $C\backslash\{0\}$ into the interior
of $C$, then the interior contains a unique eigendirection corresponding
to a real, simple and dominant eigenvalue of $A$. A result by Birkhoff
\cite{Birkhoff1957} shows that in this case the projective map $f_{A}$
induced by $A$ is a contraction on the projectivized cone with respect
to the Hilbert metric. Therefore, there is a long-known connection
between closed convex sets in $\rpn$ being mapped projectively into
their interiors, contractivity, and real simple dominant eigenvalues.
In fact, the following equivalence is well-known:
\begin{thm}
\label{thm:TFAE}For $A\in GL(n+1,\RR)$ the following statements
are equivalent:
\begin{enumerate}
\item The map $A$ has a real, simple, dominant eigenvalue.
\item There is a proper, closed, convex cone $C\subseteq\RR^{n+1}$ such
that $A$ maps $C\backslash\{0\}$ into the interior of $C$.
\item The induced projective map $f_{A}:\rpn\to\rpn$ has an attracting
fixed point.
\item There is a point $p\in\rpn$ and a dense open subset $U\subseteq\rpn$
such that for all $q\in U$ we have $f^{k}_{A}(q)\to p$ as $k\to\infty$
and this convergence is uniform on compact subsets of $U$.
\end{enumerate}
\end{thm}

Maps satisfying the conditions above are sometimes called \emph{proximal
}in the literature. The proofs in \cite{Barnsley2012}, including
the problematic part in Lemma~8, make heavy use of the equivalence
of the first three statements. As noted above, to be able to invoke
Krein-Rutman one has to know that a certain closed convex set is mapped
into its interior, but the hypothesis of statement (4) in Theorem~\ref{thm:BVThm1}
does not imply the existence of such a set. This justifies the addition
of the extra condition $\Phi_{\mcf}(\overline{U})\subseteq U$ in (4$'$).

The motivation for this paper, however, was to find out how far one
can go without requiring $\Phi_{\mcf}(\overline{U})\subseteq U$.
More specifically, we investigate what can be said about a non-singular
linear map $A$ if we only know that the associated projective map
$f_{A}$ is contractive on $\overline{U}$, or, has all its orbits
converge to a common limit (which would be the case if $f_{A}$ were
contractive). We first prove the following result (relevant definitions
will be given in the next section):
\begin{thm}
\label{thm:DomBlock}Let $A\in GL(n+1,\RR)$ and suppose there is
a nonempty open set $U\subseteq\rpn$ and a point $p_{A}\in\rpn$
such that $f^{k}_{A}(p)\to p_{A}$ as $k\to\infty$ for all $p\in U$.
Then in the complex Jordan normal form of $A$, among the Jordan blocks
corresponding to eigenvalues of maximum modulus, the maximal size
is attained in a single block with a real eigenvalue.
\end{thm}

Note that if $\mcf$ is contractive on $\overline{U}$ then each map
$f_{A}\in\mcf$ is a contraction on $\overline{U}$. Consequently,
such a point $x_{A}\in\overline{U}$ exists by the Banach Fixed Point
Theorem and the result above applies to $A$. So, when we only have
that $f_{A}$ is a contraction on $\overline{U}$, the real, simple,
dominant eigenvalue conclusion in Krein-Rutman is weakened to a dominating
eigenvector of a real eigenvalue which need not be simple.

It turns out that the unweakened conclusion is possible if we require
contractivity with respect to the natural metric:
\begin{thm}
\label{thm:Contractive}Let $A\in GL(n+1,\RR)$ and suppose there
is a closed set $C\subseteq\rpn$ with nonempty interior such that
$f_{A}$ maps $C$ into itself contractively with respect to the round
metric $d_{r}$ on $\rpn$, or any other metric which is bi-Lipschitz
equivalent to $d_{r}$. Then $f_{A}$ has a unique fixed point $p_{A}\in C$
which corresponds to a real, simple, dominant eigenvalue of $A$.
Conversely, if $A$ has a real, simple, dominant eigenvalue, then
for some nonempty open set $U$ the map $f_{A}$ is a contraction
on $C:=\overline{U}$ with respect to the round metric.
\end{thm}

Therefore, the conditions of Theorem~\ref{thm:Contractive} can be
added as a fifth item to the list of equivalences in Theorem~\ref{thm:TFAE}.

The plan of the article is as follows: In Section~\ref{sec:Preliminaries}
we introduce the necessary background and definitions. In Section~\ref{sec:Gap}
we discuss the gap in \cite[Lemma 8]{Barnsley2012} and give a counterexample.
In Section~\ref{sec:Proofs} we prove Theorems~\ref{thm:DomBlock}
and~\ref{thm:Contractive}. In the final section we comment on an
alternative statement that can be used to substitute statement (4)
in Theorem~\ref{thm:BVThm1}.

\section{Preliminaries\label{sec:Preliminaries}}

For $n\in\NN^{+}$ we will denote the $n$-dimensional real projective
space by $\rpn$. Recall that $\rpn$ is the image of $\RR^{n+1}\backslash\{0\}$
under the quotient map $\pi$ induced by the equivalence $x\sim y:\iff x=cy$
for some $c\in\RR$. Therefore, elements of $\rpn$ can be regarded
as one-dimensional subspaces of $\RR^{n+1}$. We may also think of
$\rpn$ as the sphere $\SSS^{n}$ with antipodal points being identified.
We will sometimes denote $\pi(x)$ by $[x]$.

Each non-singular linear map $A\in GL(n+1,\RR)$ induces a homeomorphism
$f_{A}:\rpn\to\rpn$ which makes the following diagram commute:
\[
\xymatrix{\RR^{n+1}\backslash\{0\}\ar[r]^{A}\ar[d]_{\pi} & \RR^{n+1}\backslash\{0\}\ar[d]^{\pi}\\
\rpn\ar[r]^{f_{A}} & \rpn.
}
\]
A \emph{projective map} on $\rpn$ is a map $f:\rpn\to\rpn$ such
that $f=f_{A}$ for some $A\in GL(n+1,\RR)$.
\begin{defn}
\label{def:RoundMetric}The \emph{round metric} $d_{r}$ on $\rpn$
is defined as follows: Given $p,q\in\rpn$ with $p=[x]$, $q=[y]$,
we set
\begin{equation}
d_{r}(p,q)=\sqrt{2\left(1-\frac{\left\langle x,y\right\rangle }{\|x\|\|y\|}\right)}\label{eq:RndMetric1}
\end{equation}
where $\left\langle \cdot,\cdot\right\rangle $ is the standard inner
product on $\RR^{n+1}$ and $\|\cdot\|$ is the standard norm.
\end{defn}

It is easy to see that if $x$ and $y$ are unit vectors then
\begin{equation}
d_{r}(p,q)=\min\{\|x-y\|,\|x+y|\}.\label{eq:RndMetric2}
\end{equation}
This is quite natural because the points $\pm x$ on $\SSS^{n}$ represent
$p$ and $\pm y$ represent $q$, so we pick the minimum Euclidean
distance between the representatives as the distance on $\rpn$. Note
that $d_{r}$ induces the standard topology on $\rpn$.

A hyperplane $H$ in $\rpn$ is simply the projective image $\pi(H')$
of a hyperplane $H'$ in $\RR^{n+1}$. A set $K\subseteq\rpn$ is
said to avoid a hyperplane if $K\cap H=\emptyset$ for some hyperplane
$H$. Given two distinct points $p,q$ in $\rpn$ and a hyperplane
$H$ not containing either point, there is a unique projective line
segment from $p$ to $q$ which does not intersect $H$. Using these
segments one can define convex sets in $\rpn$ \emph{relative to a
hyperplane} $H$. We remark that the convexity in statement (3) of
Theorem~\ref{thm:BVThm1} is in this sense and refer the reader to
\cite{Barnsley2012} for details.
\begin{defn}
\label{def:IFS}An \emph{iterated function system} (IFS) on a complete
metric space $(X,d)$ is a finite collection $\mcf=\{f_{1},\ldots,f_{m}\}$,
$m\geq1$ of maps $X\to X$. A \emph{projective IFS} on $\rpn$ is
an IFS consisting of projective maps.
\end{defn}

Next we define the mapping
\begin{equation}
\Phi_{\mcf}(E)=\bigcup^{m}_{i=1}f_{i}(E)\label{eq:MapF}
\end{equation}
for $E\subseteq X$. Continuing with the setup above, we give the
following definition from \cite{Barnsley2012}:
\begin{defn}
\label{def:Attractor}We call a nonempty compact set $K\subseteq X$
an \emph{attractor} of $\mcf$ if $\Phi_{\mcf}(K)=K$ and if there
is an open set $U\supseteq K$ such that $\lim_{k\to\infty}\Phi_{\mcf}^{k}(S)=K$
for all $\emptyset\neq S\subseteq U$ (here $\Phi_{\mcf}^{k}$ denotes
the $k$-th iterate of $\Phi_{\mcf}$). The limit here is understood
to be with respect to the Hausdorff metric $d_{H}$ induced by $d$.
The set $U$ is called a basin of attraction. Note that the definition
here depends on the metric involved.
\end{defn}

A map $f:X\to X$ is called a contraction (with respect to $d$) if
there is a constant $0<c<1$ such that $d(f(p),f(q))\leq cd(p,q)$
for all $p,q\in X$. We call the IFS $\mcf$ \emph{contractive }if
all the maps in $\mcf$ are contractions. It is easy to see that in
this case the map $\Phi_{\mcf}$ in (\ref{eq:MapF}) is a contraction
with respect to $d_{H}$. By the Blaschke Selection Theorem (see \cite{Bishop_Peres_2016}
for a proof), in a complete metric space the set of nonempty compact
subsets is a complete metric space under the induced Hausdorff metric.
Hutchinson's celebrated work \cite{Hutchinson} makes use of this
fact and the Banach Fixed Point Theorem to prove that for a contractive
IFS on a complete metric space, there is a unique nonempty compact
set $K$ such that $\Phi_{\mcf}(K)=K$. In this case this set $K$
is an attractor for $\mcf$ in the sense above and the whole space
$X$ is a basin of attraction.

Note that in the contractive case if $(X,d)$ is a compact space to
begin with, then $K$ is the intersection of the nested chain of compact
sets
\[
X\supseteq\Phi_{\mcf}(X)\supseteq\Phi_{\mcf}^{2}(X)\supseteq\Phi_{\mcf}^{3}(X)\supseteq\cdots.
\]
If $d'$ is another metric on $X$ that induces the same topology,
then for any $\ep>0$ the open $\ep$-neighborhood $U=K(\ep,d')$
of $K$ with respect to $d'$ is an open set (with respect to $d$),
thus $\Phi_{\mcf}^{k}(X)\subseteq U$ for all $k$ large enough. Conversely,
given any $p\in X$ and any finite collection of $\ep$-balls with
respect to $d'$ covering $K$, since $\Phi_{\mcf}^{k}(\{p\})\to K$
with respect to $d_{H}$, each of these balls will contain elements
of $\Phi_{\mcf}^{k}(\{p\})$ for all $k$ large enough. Combining
these observations we see that for any $S\neq\emptyset$ we have $\Phi_{\mcf}^{k}(S)\to K$
with respect to $d'_{H}$ as well. Therefore, for a contractive IFS
on a compact metric space $(X,d)$, the unique invariant set $K$
which exists by Hutchinson's result is an attractor with basin $X$
not only for $d$, but also for any other metric $d'$ on $X$ that
induces the same topology as $d$.

We now review some facts about linear maps $A\in GL(n+1,\RR)$. We
call an eigenvalue $\la$ of $A$ a \emph{dominant} eigenvalue if
$|\la|>|\la'|$ for any other eigenvalue $\la'$ of $A$. We call
$\la$ a \emph{simple }eigenvalue if its algebraic multiplicity is
one (equivalently, if the corresponding generalized eigenspace is
one-dimensional).

Following \cite{Barnsley2012}, we will call $p\in\rpn$ and \emph{attractive
fixed point} of $f_{A}$ if $f_{A}(p)=p$ and $f_{A}$ is a contraction
with respect to $d_{r}$ on some ball centered at $p$. It is well-known
that $p$ is an attractive fixed point of $f_{A}$ if and only if
$p=[x]$ where $x$ is an eigenvector corresponding to a real, simple,
dominant eigenvalue. In this case, if $H_{A}'$ is the hyperplane
spanned by all the remaining generalized eigenspaces, then $H_{A}'$
is invariant under $A$, and the complement of the projective hyperplane
$H_{A}=\pi(H'_{A})$ is a basin of attraction of $\{p\}$ for $f_{A}$.
We will call $H_{A}$ the \emph{repelling hyperplane} of $f_{A}$.
The complement of the repelling hyperplane can be taken as the set
$U$ in Theorem~\ref{thm:TFAE}(4) (see e.g.~\cite{GuivarchRaugi1985,Benoist1997}
for details).

The proofs of such results mostly rely on the study of the Jordan
blocks of $A$ and their iterations. This is going to be our main
tool as well. We note the following standard linear algebra facts
(see, for example, \cite{HoffmanKunze1971} or \cite{shilov1977linear}):
For a $D\times D$ complex Jordan block
\begin{equation}
J=\begin{bmatrix}\la & 1 & 0 & \cdots & 0\\
0 & \la & 1 & \cdots & 0\\
0 & 0 & \la & \cdots & 0\\
\vdots & \vdots & \vdots & \ddots & 1\\
0 & 0 & 0 & \cdots & \la
\end{bmatrix},\label{eq:J}
\end{equation}
with $\la\neq0$, its iterate $J^{k}$ for $k\geq D-1$ has the form
\begin{equation}
J^{k}=\begin{bmatrix}\la^{k} & {k \choose 1}\la^{k-1} & {k \choose 2}\la^{k-2} & \cdots & {k \choose D-1}\la^{k-D+1}\\
0 & \la^{k} & {k \choose 1}\la^{k-1} & \cdots & {k \choose D-2}\la^{k-D+2}\\
0 & 0 & \la^{k} & \cdots & {k \choose D-3}\la^{k-D+3}\\
\vdots & \vdots & \vdots & \ddots & \vdots\\
0 & 0 & 0 & \cdots & \la^{k}
\end{bmatrix}.\label{eq:Jk}
\end{equation}
That is, the terms on the $i$th diagonal above the main diagonal
are ${k \choose i}\la^{k-i}$. As $k\to\infty$ this term is asymptotically
equal to $\frac{k^{i}}{i!}\la^{k-i}$ in the sense that their ratios
are $1+O(1/k)$. The dominant term in $J^{k}$ is the upper right
corner term which dominates the others by a factor of $O(k)$. Given
a Jordan block as in (\ref{eq:J}) which arises from a generalized
eigenbasis representation of a matrix, we will call the generalized
eigenvectors corresponding to the leftmost and rightmost columns of
$J$ the first and last generalized eigenvectors of the block, respectively.

In the real Jordan normal form of a real matrix, the Jordan blocks
corresponding to a real $\la$ are as in (\ref{eq:J}), whereas for
non-real complex $\la=|\la|e^{i\theta}$ the blocks are of the form
\begin{equation}
J=\begin{bmatrix}|\la|R_{\theta} & I_{2} & 0_{2} & \cdots & 0_{2}\\
0_{2} & |\la|R_{\theta} & I_{2} & \cdots & 0_{2}\\
0_{2} & 0_{2} & |\la|R_{\theta} & \cdots & 0_{2}\\
\vdots & \vdots & \vdots & \ddots & I_{2}\\
0_{2} & 0_{2} & 0_{2} & \cdots & |\la|R_{\theta}
\end{bmatrix},\label{Jrealblock}
\end{equation}
where $0_{2}$ and $I_{2}$ are the $2\times2$ zero and identity
matrices, respectively, and
\[
R_{\theta}=\begin{bmatrix}\cos\theta & -\sin\theta\\
\sin\theta & \cos\theta
\end{bmatrix}
\]
is the rotation matrix by angle $\theta$. A $D\times D$ block in
the complex form corresponds to a $2D\times2D$ block in the real
form. The structure of $J^{k}$ is similar to (\ref{eq:Jk}) with
$|\la|^{i}R^{i}_{\theta}$ instead of $\la^{i}$, and $0_{2}$ instead
of $0$.

\section{Discussion of the gap in the proof of Theorem~\ref{thm:BVThm1}\label{sec:Gap}}

The implication (4)$\implies$(1) in Theorem~\ref{thm:BVThm1} is
proved in \cite[Lemma 8]{Barnsley2012}. The starting assumption is
that $\mcf$ is contractive with respect to some metric $d$ on $\overline{U}$
for some nonempty open set $U$ (it is assumed that $d$ induces the
standard topology on $\overline{U}$ inherited from $\rpn$). By compactness
$(\overline{U},d)$ is a complete metric space, so, referring to Hutchinson~\cite{Hutchinson}
it is concluded that $\mcf$ has an attractor $K\subseteq U$. But
obviously one can only conclude that $K\subseteq\overline{U}$, and
this is an attractor in the sense of Definition~\ref{def:Attractor}
only in the relative topology of the subspace $(\overline{U},d)$
of $\rpn$.

Indeed, one can consider a projective IFS consisting of a single map
$\mcf=\{f_{A}\}$ where $A$ has a real, simple, dominant eigenvalue.
Then $f_{A}$ will have a unique attracting fixed point $p$. If $U$
is any small enough open set such that $p\in\del U$ and $\overline{U}\subseteq\rpn\backslash H_{A}$,
then $\mcf$ will be contractive on $\overline{U}$ with respect to
$d_{r}$, yet its attractor $K=\{p\}$ will not be a subset of $U$. 

This is a fundamental gap in the proof, because the definition of
an attractor (in $\rpn$) requires an open set (in $\rpn$), the basin
of attraction, containing $K$ in which iterates of nonempty sets
converge to $K$ with respect to the induced Hausdorff metric. However,
if $K\cap\del U\neq\emptyset$ then $K$ need not have any open neighbourhoods
contained in $\overline{U}$, and $d$ need not even be defined outside
$\overline{U}$.

With the assumption that $K\subseteq U$ the authors go on to argue
that by the Banach Fixed Point Theorem each map $f\in\mcf$ has an
attracting fixed point $p_{f}$. It is then shown that $p_{f}\in K$
and that $K$ avoids $H_{f}$, the repelling hyperplane of $f$.

Banach Fixed Point Theorem does indeed prove the existence of a unique
fixed point $p_{f}$ of $f$ in $\overline{U}$. That $p_{f}\in K$
can be concluded directly from Hutchinson's theorem, without needing
$p_{f}$ to be an attracting fixed point. If it is known that $p_{f}\in U$
(as the authors assume), then it is indeed an attracting fixed point
because a small closed ball centered at $p_{f}$ is a closed convex
set that is mapped into its interior, and one can invoke Krein-Rutman
to conclude that it is an attracting fixed point. But even though
attractivity of the fixed point is not needed for the conclusion $p_{f}\in K$,
to speak of the repelling hyperplane $H_{f}$ one still needs that
$p_{f}$ corresponds to a real, simple and dominant eigenvalue, so
the attractivity of the fixed point is again needed.

Therefore one has to impose extra conditions to guarantee that $K\subseteq U$,
and the most natural one is to assume that $\Phi_{\mcf}(\overline{U})\subseteq U$,
leading to the suggested alternative statement (4$'$) given in Section~\ref{sec:Introduction}.

We would also like to remark that when $\Phi_{\mcf}^{k}(\overline{U})\to K$
as in our case, the authors of \cite{Barnsley2012} in a subsequent
work \cite[Theorem 3.4]{Barnsley2013_Conley} derive the existence
of a set $Q$ (called an attractor block) with $\Phi_{\mcf}(\overline{Q})\subseteq\mathrm{int}(Q)$
and $\Phi_{\mcf}^{k}(\overline{Q})$ decreasing to $K$, but under
the assumption that $K\subseteq U$ in the first place.

\section{Proofs of the main results\label{sec:Proofs}}

We begin with two simple lemmas. The first one is a fairly standard
result in linear algebra so we omit its proof.
\begin{lem}
\label{lem:Kreyszig}Suppose $\{w_{1},\ldots,w_{k}\}$ is a linearly
independent set of vectors in $\RR^{n+1}$. Then there are constants
$c_{1},c_{2}>0$ such that for any scalars $\beta_{1},\ldots,\beta_{k}\in\RR$
we have
\[
c_{1}\sum^{k}_{j=1}|\beta_{j}|\leq\left\Vert \sum^{k}_{j=1}\beta_{j}w_{j}\right\Vert \leq c_{2}\sum^{k}_{j=1}|\beta_{j}|.
\]
\end{lem}

\begin{lem}
\label{lem:Lemma}If $y\in\RR^{n+1}\backslash\{0\}$ then there are
$\ep,c>0$ such that for any $z\in\RR^{n+1}\backslash\{0\}$ in the
$\ep$-neighborhood of $y$ we have
\[
d_{r}([y],[z])\leq c\|y-z\|.
\]
\end{lem}

\begin{proof}
Let $B(y,\ep)$ denote the open ball centered at $y$ of radius $\ep$.
Let $\Pi:\RR^{n+1}\backslash\{0\}\to\SSS^{n}$ be the radial projection.
We can choose $0<\ep<\|y\|$ so small that the Euclidean distance
between the sets $\Pi(B(y,\ep))$ and the antipodal image $-\Pi(B(y,\ep))$
is larger than the diameter of $\Pi(B(y,\ep))$. Then, by the observation
in (\ref{eq:RndMetric2}) we have that for any $z\in B(y,\ep)$
\[
d_{r}([y],[z])=d_{r}([\Pi y],[\Pi z])=\|\Pi y-\Pi z\|.
\]
Now simply observe that $\Pi$ is a Lipschitz map on $B(y,\ep)$.
\end{proof}

\begin{proof}[Proof of Theorem~\ref{thm:DomBlock}]
Suppose $\mathcal{B}=(v_{1},\ldots,v_{n+1})$ is a generalized eigenbasis
for $A$ so that the representation of $A$ with respect to $\mcb$
has the real Jordan normal form. Since for any $c\neq0$ we have $f_{A}=f_{cA}$,
we can without loss of generality assume that the maximum of the moduli
of the eigenvalues of $A$ is 1. Let us call en eigenvalue of modulus
1 a ``maximal eigenvalue''.

Since $U$ is open in $\rpn$, we can find a point $p=[x]\in U$ such
that
\[
x=\sum^{n+1}_{i=1}\al_{i}v_{i},\quad\al_{i}\in\RR
\]
holds with $\al_{i}\neq0$ for all $i$. We fix this element $x$.
By assumption we have $f^{k}_{A}(p)\to p_{A}$ as $k\to\infty$.

Now let $D\geq1$ be the maximum size of a Jordan block corresponding
to a maximal eigenvalue in the complex Jordan normal form of $A$.
Consider the blocks of maximal eigenvalues that achieve this maximal
size. Let $k_{0}\in\{0,1\}$ be such that $2k+k_{0}-D+1$ is even
for all $k\geq0$.

\emph{Case 1:} All such blocks correspond to real eigenvalues $\la=\pm1$.
Suppose the number of such blocks is $l$. We will show that we get
a contradiction if $l\geq2$.

Assume that $l\geq2$. By relabeling if necessary, without loss of
generality we may assume that in the real Jordan normal form these
are the first $l$ Jordan blocks (counting from top left), so that
the corresponding eigenvectors are $v_{jD+1}$, $j=0,\ldots,l-1$.
Using the observations at the end of Section~\ref{sec:Preliminaries},
we can see that for any large enough $k$
\[
\frac{1}{{2k+k_{0} \choose D-1}}A^{2k+k_{0}}x=y+z_{k}
\]
where
\[
y=\al_{D}v_{1}+\al_{2D}v_{D+1}+\cdots+\al_{lD}v_{(l-1)D+1}\quad\text{and}\quad\|z_{k}\|=O(1/k).
\]
The term $z_{k}$ incorporates all the other basis vectors $v_{j}$
whose coefficients are dominated by those forming $y$. But for any
$k$ we have
\[
f^{k}_{A}(p)=[A^{k}x]=\left[\frac{1}{{k \choose D-1}}A^{k}x\right].
\]
In the light of Lemma~\ref{lem:Lemma} we can conclude that
\[
\lim_{k\to\infty}f^{2k+k_{0}}_{A}(p)=\lim_{k\to\infty}[y+z_{k}]=[y]=p_{A}.
\]
Using the fact that $U$ is an open set, we can find arbitrarily small
$\delta>0$ such that for
\[
x'=x+\delta v_{D}
\]
we still have $p':=[x']\in U$. Note that if $y'=y+\delta v_{D}$
then $[y]\neq[y']$. This last statement follows from the fact that
since $l\geq2$ and $a_{jD}\neq0$ for all $j$, the tuples
\[
(\al_{D},\al_{2D},\ldots,\al_{lD})\quad\text{and}\quad(\al_{D}+\delta,\al_{2D},\ldots,\al_{lD})
\]
are not proportional. But repeating the analysis above with $x'$
instead of $x$, we get that
\[
\lim_{k\to\infty}f^{2k+k_{0}}_{A}(p')=[y']\neq[y]=p_{A},
\]
contradicting our hypothesis. 

\emph{Case 2:} There are non-real eigenvalues of unit modulus with
Jordan blocks attaining the maximal size. Again we may assume that
in the real Jordan normal form the first $l\geq1$ Jordan blocks are
the ones with maximal dimension $2D\times2D$. Suppose the rotation
matrix in block $j$ is $R_{\theta_{j}}$. As higher iterates of $A$
are considered, in each block the first two vectors will dominate
the others. More precisely, we have
\[
\frac{1}{{2k+k_{0} \choose D-1}}A^{2k+k_{0}}x=y_{k}+y_{R}+z_{k}
\]
where
\begin{itemize}
\item the terms $y_{k}$ are of the form
\[
y_{k}=\sum^{l}_{j=1}\left(\al^{(k)}_{2Dj-1}v_{2D(j-1)+1}+\al^{(k)}_{2Dj}v_{2D(j-1)+2}\right)
\]
with
\[
\begin{bmatrix}\al^{(k)}_{2Dj-1}\\
\al^{(k)}_{2Dj}
\end{bmatrix}=R^{2k+k_{0}}_{\theta_{j}}\begin{bmatrix}\al_{2Dj-1}\\
\al_{2Dj}
\end{bmatrix},\quad j=1,\ldots,l,
\]
\item the term $y_{R}$ corresponds to maximal blocks with real eigenvalues
$\pm1$ as explained in Case 1. If no such blocks exist, then we simply
take $y_{R}=0$,
\item the $z_{k}$ term, as in Case 1, is $O(1/k)$ and incorporates all
other summands which get dominated by the terms forming $y_{k}$ and
$y_{R}$.
\end{itemize}
We can then select a subsequence $(2k_{s}+k_{0})^{\infty}_{s=1}$
such that as $s\to\infty$, for each $j=1,\ldots,l$ we have the rotations
$R^{2k_{s}+k_{0}}_{\theta_{j}}$ converge to a fixed rotation $R_{\phi_{j}}$.
Let
\[
\begin{bmatrix}\beta_{2Dj-1}\\
\beta_{2Dj}
\end{bmatrix}=R_{\phi_{j}}\begin{bmatrix}\al_{2Dj-1}\\
\al_{2Dj}
\end{bmatrix},\quad j=1,\ldots,l.
\]
We then have
\[
\frac{1}{{2k_{s}+k_{0} \choose D-1}}A^{2k_{s}+k_{0}}x=y+y_{R}+\tilde{z}_{k_{s}}
\]
where
\begin{itemize}
\item the term $y$ is given by
\[
y=\sum^{l}_{j=1}\left(\beta_{2Dj-1}v_{2D(j-1)+1}+\beta_{2Dj}v_{2D(j-1)+2}\right),
\]
\item the term $y_{R}$ is as before,
\item $\tilde{z}{}_{k_{s}}\to0$ as $s\to\infty$. Note that indeed $\tilde{z}_{k_{s}}=z_{k_{s}}+y_{k_{s}}-y$.
\end{itemize}
Consequently, again by invoking Lemma~\ref{lem:Lemma} we conclude
that
\[
\lim_{s\to\infty}f^{2k_{s}+k_{0}}_{A}(p)=[y+y_{R}]=p_{A}.
\]
The final step is similar to the one in the previous case. Let $\delta>0$
be so small that for $x'=x+\delta v_{2D}$ we have
\[
p':=[x']\in U.
\]
Repeating the process above with $x'$ instead of $x$, we find that
\[
\lim_{s\to\infty}f^{2k_{s}+k_{0}}_{A}(p')=[y'+y_{R}]
\]
where
\[
y'=\beta'_{2D-1}v_{1}+\beta'_{2D}v_{2}+\sum_{j>1}\left(\beta_{2Dj-1}v_{2D(j-1)+1}+\beta_{2Dj}v_{2D(j-1)+2}\right)
\]
(note that the last sum could be empty). The coefficients $\beta'_{2D-2}$
and $\beta'_{2D-1}$ satisfy
\[
\begin{bmatrix}\beta'_{2D-1}\\
\beta'_{2D}
\end{bmatrix}=R_{\phi_{1}}\begin{bmatrix}\al_{2D-1}\\
\al_{2D}+\delta
\end{bmatrix}.
\]
Since (considered as vector in $\RR^{2}$)
\[
\begin{bmatrix}\al_{2D-1}\\
\al_{2D}
\end{bmatrix}\quad\text{and}\quad\begin{bmatrix}\al_{2D-1}\\
\al_{2D}+\delta
\end{bmatrix}
\]
are not parallel, nor are their images under $R_{\phi_{j}}$. Therefore,
the coefficient pair $(\beta_{2D-1},\beta_{2D})$ is not proportional
to the pair $(\beta'_{2D-1},\beta'_{2D})$. Since these are the coefficients
of $v_{1}$ and $v_{2}$ in the $\mcb$-basis expansions of $y+y_{R}$
and $y'+y_{R}$, respectively, it follows that
\[
p_{A}=[y+y_{R}]\neq[y'+y_{R}],
\]
therefore
\[
\lim_{s\to\infty}f^{2k_{s}+k_{0}}_{A}(p')\neq p_{A},
\]
contradiction.

In conclusion, the only remaining possibility is that for eigenvalues
of maximal modulus, the maximal block size is achieved by a real eigenvalue
and in a single Jordan block.
\end{proof}

We are now ready to prove Theorem~\ref{thm:Contractive}:
\begin{proof}[Proof of Theorem~\ref{thm:Contractive}]
The converse part is already well-known, so we skip to the proof
of the forward direction.

Suppose $d$ is bi-Lipschitz equivalent to $d_{r}$ and that $f_{A}$
maps $C$ into itself contractively with respect to $d$. Since $d$
induces the same topology on $C$ as $d_{r}$, the space $(C,d)$
is compact and the Banach Fixed Point Theorem applies. Let $U=\mathrm{int}\,C$
be the interior. As $U\neq\emptyset$, the hypothesis of Theorem~3
is satisfied and we conclude that of all the eigenvalues of maximum
modulus, the largest Jordan block size in the complex form occurs
at a single block of a real eigenvalue.

As was done in the previous proof, by scaling $A$ with a suitable
real number we may assume that this unique largest block of size $D\times D$
corresponds to eigenvalue $\la=1$ (so that all eigenvalues have modulus
1 at most). It now suffices to show that $D=1$, because this means
that there are no other Jordan blocks for eigenvalues of unit modulus,
thus $\la=1$ is a simple, dominant eigenvalue.

Suppose $D\geq2$. As before, let $\mathcal{B}=(v_{1},\ldots,v_{n+1})$
be a generalized eigenbasis for $A$ producing the real Jordan normal
form and without loss of generality the maximal $D\times D$ block
for $\la=1$ is the upper left block. Let $x\in\RR^{n+1}\backslash\{0\}$
be such that
\begin{equation}
x=\sum^{n+1}_{i=1}\al_{i}v_{i},\quad\al_{i}\in\RR\label{eq:x}
\end{equation}
and $p:=[x]\in U$. Since $U$ is an open set, we may choose $x$
such that
\begin{equation}
\al_{D}\neq0\quad\text{and}\quad\al_{D}+\al_{D-1}\neq0.\label{eq:x_condition}
\end{equation}

The idea is that, as a consequence of $\al_{D}$ being non-zero, in
the $\mcb$-basis expansion of the iterate $A^{k}x$, the only term
of growth order $k^{D-1}$ is ${k \choose D-1}\al_{D}v_{1}$. As the
analysis in the previous proof shows, iterates of $p$ under $f_{A}$
converge to $p_{A}=[v_{1}]$ which is the unique fixed point of $f_{A}$
in $C$. Next, we collect all the terms of growth order $k^{D-2}$
as follows:

Consider (if there are any) the $2(D-1)\times2(D-1)$ real Jordan
blocks corresponding to a complex eigenvalue of modulus 1. For each
such block whose last two generalized eigenvectors are $v_{j-1}$
and $v_{j}$, respectively, and whose rotation term as in (\ref{Jrealblock})
is $R_{\theta_{j}}$, let
\begin{equation}
\begin{bmatrix}\al^{(k)}_{j-1}\\
\al^{(k)}_{j}
\end{bmatrix}:=R^{k}_{\theta_{j}}\begin{bmatrix}\al_{j-1}\\
\al_{j}
\end{bmatrix},\quad j=1,\ldots,l.\label{eq:TypeI}
\end{equation}
Let $J_{1}$ be the set of indices $j$ as above and let $J_{2}$
be the set of indices $j$ such that $v_{j}$ is the last generalized
eigenvector of a $(D-1)\times(D-1)$ Jordan block of a real eigenvalue
of modulus 1.

Note that for each $j\in J_{1}$ the first two vectors in the Jordan
block containing $v_{j}$ are $v_{j-2(D-1)+1}$ and $v_{j-2(D-1)+2}$.
Similarly for $j\in J_{2}$ the first generalized eigenvector of the
real block is $v_{j-(D-1)+1}$. Considering the general form of the
iterates of Jordan blocks as in (\ref{eq:Jk}), we see that for $k$
large enough
\[
\frac{1}{{k \choose D-1}}A^{k}x=\alpha_{D}v_{1}+\frac{D-1}{k-D+2}v_{k}+z_{k}
\]
where
\[
v_{k}=(\al_{D}+\al_{D-1})v_{2}+\sum_{j\in J_{1}}(\beta^{(k)}_{j-1}v_{j-2(D-1)+1}+\beta^{(k)}_{j}v_{j-2(D-1)+2})+\sum_{j\in J_{2}}\al_{j}v_{j-(D-1)+1}
\]
and $\|z_{k}\|=O(1/k^{2})$. In the light of Lemma~\ref{lem:Kreyszig},
since $\al_{D}+\al_{D-1}\neq0$ and since the terms $\beta^{(k)}_{j-1},\beta^{(k)}_{j}$
are bounded as $k\to\infty$, we have that the norms $\|v_{k}\|,k\geq1$
are bounded above and below by positive constants. Now
\[
d_{r}(f^{k}_{A}(p),p_{A})=d_{r}([A^{k}x],[v_{1}])=d_{r}\left(\left[\frac{1}{{k \choose D-1}}A^{k}x\right],[\alpha_{D}v_{1}]\right)=d_{r}\left(\left[\alpha_{D}v_{1}+\frac{D-1}{k-D+2}v_{k}+z_{k}\right],[\al_{D}v_{1}]\right).
\]
Making use of this last expression and recalling the definition (\ref{eq:RndMetric1})
of the round metric, it is simple to show that there are constants
$c_{1},c_{2}>0$ such that for all $k$
\[
\frac{c_{1}}{k}\leq d_{r}(f^{k}_{A}(p),p_{A})\leq\frac{c_{2}}{k}.
\]
By the bi-Lipschitz equivalence of $d$ and $d_{r}$, we can conclude
that there are $c_{1}',c_{2}'>0$ with
\[
\frac{c_{1}'}{k}\leq d(f^{k}_{A}(p),p_{A})\leq\frac{c_{2}'}{k}.
\]
In other words, $f^{k}_{A}(p)$ converges to the fixed point with
speed comparable to $1/k$ with respect to the metric $d$. But if
$d$ is a contraction then the convergence speed must be geometric.
This contradiction shows that $D=1$, and the result is proved.
\end{proof}

\section{Concluding remarks\label{sec:Concluding-remarks}}

Theorem~\ref{thm:DomBlock} can be considered as a weak form of proximality.
While proximality is equivalent to orbits converging to a common limit
on a dense open set and the convergence being uniform on compact sets,
Theorem~\ref{thm:DomBlock} assumes the weaker hypothesis that there
is a common limit of orbits on some open set. The conclusion is the
existence of a unique dominant Jordan block of a real eigenvalue,
but the eigenvalue itself need not be dominant or simple.

Theorem~\ref{thm:Contractive} is a Krein-Rutman type theorem whose
hypothesis involves a certain set being mapped into itself by $f_{A}$.
Whereas Krein-Rutman requires this set to be a proper, closed, convex
cone and that the set be mapped into its interior, our result requires
the set to be a closed set with nonempty interior, dropping the requirements
about convexity and mapping into the interior. It replaces these with
the assumption of contractivity with respect to certain metrics which
can be said to be the natural metrics to use on (subsets of) $\rpn$.

Finally, we turn the reader's attention to the following: If one goes
through the proof of the implication (3)$\implies$(4) in \cite{Barnsley2012},
one will observe that the open set $U$ constructed there is of the
form $U=\mathrm{int}\left(\bigcup_{i}C_{i}\right)$ where the union
is a finite union of disjoint convex bodies in $\rpn$ (recall our
remarks right before Definition~\ref{def:IFS} about convexity in
$\rpn$). It can be seen that the metric $d$ constructed on $\overline{U}=\bigcup_{i}C_{i}$
is bi-Lipschitz equivalent to the round metric $d_{r}$ on each $C_{i}$
(see \cite[Remark 4]{Barnsley2012}), thus, on all of $C=\overline{U}$.
Therefore, in Theorem~\ref{thm:BVThm1}, if the statement (4) is
substituted with
\begin{enumerate}
\item [(4$''$)]There is a closed set $C\subseteq\rpn$ with nonempty interior
such that $\mcf$ is contractive on $C$ with respect to a metric
$d$ which is bi-Lipschitz equivalent to the round metric $d_{r}$,
\end{enumerate}
then the implication (3)$\implies$(4$''$) remains valid and (4$''$)$\implies$(1)
can be proved with the help of Theorem~\ref{thm:Contractive}. We
give a sketch of the proof:

If statement (4$''$) holds, then each $f\in\mcf$ has a real, simple,
dominant eigenvalue by Theorem~\ref{thm:Contractive}. Therefore,
the repelling hyperplane $H_{f}$ exists for each $f\in\mcf$. One
can easily show that $C$ avoids $H_{f}$ for all $f\in\mcf$ (this
is done exactly as in \cite[Lemma 8]{Barnsley2012}: The fixed point
of $f$ is outside $H_{f}$ which is $f$-invariant). It follows that
for each $f\in\mcf$ there is an open set $V_{f}$ such that
\[
C\subseteq V_{f}\subseteq\overline{V_{f}}\subseteq\rpn\backslash H_{f}
\]
and $f(\overline{V_{f}})\subseteq V_{f}$. Taking $V=\bigcap_{f\in\mcf}V_{f}$
we get a nonempty open set $V$ avoiding a hyperplane with $\Phi_{\mcf}(\overline{V})\subseteq V$.
This is statement (2) in Theorem~\ref{thm:BVThm1}. Then the implications
(2)$\implies$(3)$\implies$(4$'$)$\implies$(1) follow as before.

Theorem~\ref{thm:BVThm1} with statement (4$''$) can be viewed then
as a multi-function generalization of Theorem~\ref{thm:Contractive}:
While the latter concerns a single projective map and its attracting
fixed point, the former concerns a finite collection of projective
maps under the same hypothesis, and the object that corresponds to
an attracting fixed point is now is the attractor set.

\bibliographystyle{plain}
\bibliography{article_bib}

\end{document}